\documentclass[a4 paper,12pt]{article}
\usepackage[top=3cm,bottom=3cm,left=2.5cm,right=2.5cm]{geometry}
\usepackage{tikz, color,xcolor}
\usepackage{caption}
\usepackage{amsmath}
\usepackage{graphics}
\usepackage{mathrsfs}
\usepackage{subcaption}
\usepackage{amsmath}
\usepackage{amsfonts,amsthm,amssymb,mathrsfs}
\IfFileExists{bbding.sty}{\usepackage{bbding}}{}
\usepackage{float}
\usepackage{graphics,epstopdf}
\usepackage{graphics,multicol}
\usepackage{graphicx}
\usepackage{color}
\usepackage{enumerate}
\usepackage{caption}
\usepackage{rotating}
\usepackage{lscape}
\usepackage{longtable}
\allowdisplaybreaks[4]
\usepackage{tabularx}
\usepackage[colorlinks=true,anchorcolor=blue,filecolor=blue,linkcolor=blue,urlcolor=blue,citecolor=blue]{hyperref}
\IfFileExists{extarrows.sty}{\usepackage{extarrows}}{}
\usepackage{cite}
\usepackage{latexsym,bm}
\usepackage{mathtools}
\newtheorem{theorem}{Theorem}
\newtheorem{prob}{Problem}

\newtheorem{lemma}{Lemma}

\newtheorem{remark}{Remark}

\newtheorem{claim}{Claim}

\renewcommand\proofname{\bf Proof}

\definecolor{ECUST}{RGB}{0,106,167}
\addtocounter{section}{0}

\makeatletter
\newsavebox\myboxA
\newsavebox\myboxB
\newlength\mylenA
\newcommand*\xoverline[2][0.75]{%
\sbox{\myboxA}{$\m@th#2$}%
\setbox\myboxB\null
\ht\myboxB=\ht\myboxA%
\dp\myboxB=\dp\myboxA%
\wd\myboxB=#1\wd\myboxA
\sbox\myboxB{$\m@th\overline{\copy\myboxB}$}
\setlength\mylenA{\the\wd\myboxA}
\addtolength\mylenA{-\the\wd\myboxB}%
\ifdim\wd\myboxB<\wd\myboxA%
\rlap{\hskip 0.5\mylenA\usebox\myboxB}{\usebox\myboxA}%
\else
\hskip -0.5\mylenA\rlap{\usebox\myboxA}{\hskip 0.5\mylenA\usebox\myboxB}%
\fi}
\makeatother
\hypersetup{pdftitle={The largest eigenvalue of unbalanced signed graphs with given order and negative girth},pdfauthor={}}

\definecolor{neg}{RGB}{188,31,52}
\definecolor{groupedge}{RGB}{0,104,84}
\definecolor{region}{RGB}{241,245,249}
\definecolor{endset}{RGB}{215,231,244}
\definecolor{midset}{RGB}{216,239,231}
\definecolor{regiontext}{RGB}{35,74,112}
\definecolor{focusline}{RGB}{178,218,237}

\usetikzlibrary{arrows.meta}
\tikzset{
  sg/.style={line cap=round,line join=round,font=\small,inner sep=1.6pt},
  vertex/.style={circle,fill=black,draw=black,minimum size=5pt,inner sep=0pt,outer sep=0pt},
  sgedge/.style={draw=black,line width=1.02pt},
  sgred/.style={draw=neg,line width=1.48pt},
  sggroup/.style={draw=groupedge,line width=1.25pt},
  sgselected/.style={draw=focusline,line width=5.5pt},
  change/.style={-{Stealth[length=5.5pt,width=6pt]},draw=regiontext,line width=.85pt},
  vset/.style={circle,fill=endset,draw=regiontext,line width=.65pt,minimum size=9mm,inner sep=0pt},
  groupname/.style={text=regiontext,font=\small},
  bg/.style={fill=region,rounded corners=4pt},
  side/.style={fill=endset,rounded corners=3pt},
  middle/.style={fill=midset,rounded corners=3pt}
}
\newcommand{\sgdot}[1]{\node[vertex] at (#1) {};}

\newcommand{\sgneg}[2]{\draw[sgred] (#1)--node[below=0.1pt,text=neg,font=\footnotesize] {$-$} (#2);}
\begin{document}
\title{\bf The largest eigenvalue of unbalanced signed graphs with given negative girth}%
\author{
Yongang Wang{\footnotesize $^{a}$}\footnote{Corresponding author. Email: yongang\_wang@163.com}, 
 Francesco Belardo{\footnotesize $^{b}$},  Xingkun Song{\footnotesize $^{c}$},{\footnotesize $^{d}$}
\\[2mm]
{\footnotesize $^{a}$}\small School of Mathematics, China University of Mining and Technology,\\
\small Xuzhou, Jiangsu 221116, P.R. China\\
{\footnotesize $^{b}$}\small Department of Mathematics and Applications ``R. Caccioppoli'',\\
\small University of Naples Federico II, Italy\\
{\footnotesize $^{c}$}\small School of Mathematics and Statistics, Qinghai Minzu University, \\ \small Xining, Qinghai 810007, P.R. China\\
{\footnotesize $^{d}$}\small Qinghai Institute of Applied Mathematics, \\ \small Xining, Qinghai 810007, P.R. China}
\date{}
\maketitle
{\flushleft\large\bf Abstract}
The negative girth of an unbalanced signed graph is the length of its shortest negative cycle. In this paper, we determine the maximum index among all unbalanced signed graphs of order $n$ and negative girth $g$, where $3\leq g\leq n$, and characterize the extremal signed graph. It is obtained from an all-positive $K_{n-g+3}$ by replacing an edge with a path of length $g-2$ containing exactly one negative edge. We also give a sharp condition on the largest eigenvalue for the existence of a negative cycle of length less than $g$.

\begin{flushleft}
\textbf{Keywords:} Signed graph; negative girth; largest eigenvalue
\end{flushleft}
\textbf{AMS Classification:} 05C50; 05C22; 05C35

\section{Introduction}
All graphs considered in this paper are simple. Let $\mathcal{F}$ be a family of graphs. A graph $G$ is said to be $\mathcal{F}$-free if it contains no member of $\mathcal{F}$ as a subgraph. A spectral Tur\'{a}n problem is to determine the maximum spectral radius among all $\mathcal{F}$-free graphs of order $n$ and to characterize the extremal graphs. For graphs without paths or cycles of prescribed lengths, Nikiforov \cite{proposeNikiforov} obtained several sharp bounds. In this paper, we consider a spectral extremal problem for signed graphs without short negative cycles.

A \textit{signed graph} $\Gamma=(G,\sigma)$ consists of an underlying graph $G=(V(G),E(G))$ and a sign function $\sigma:E(G)\rightarrow\{-1,1\}$. An edge $e$ is positive (resp. negative) if $\sigma(e)=1$ (resp. $\sigma(e)=-1$). The sign of a path or a cycle is the product of the signs of its edges. A signed graph is \textit{balanced} if all its cycles are positive and \textit{unbalanced} otherwise. The length of a shortest negative cycle of an unbalanced signed graph $\Gamma$ is called its \textit{negative girth}, denoted by $g^-(\Gamma)$. Let $V(G)=\{v_1,v_2,\ldots,v_n\}$. The adjacency matrix of $\Gamma$ is $A(\Gamma)=(a_{ij}^{\sigma})$, where $a_{ij}^{\sigma}=\sigma(v_iv_j)$ if $v_i\sim v_j$ and $a_{ij}^{\sigma}=0$ otherwise. The largest eigenvalue of $A(\Gamma)$ is called the \textit{index} of $\Gamma$ and denoted by $\lambda_1(\Gamma)$.

Acharya \cite{cycle} proved that a signed graph is balanced if and only if it has the same spectrum as its underlying graph. For an unbalanced signed graph, Stani\'{c} \cite[Theorem 5.1]{Walks} showed that
$$g^-(\Gamma)=\min\{k\geq1:\operatorname{tr}(A(G)^k)>\operatorname{tr}(A(\Gamma)^k)\}.$$
In fact, the difference of the two traces is twice the number of negative closed walks of length $k$, and a shortest negative closed walk is a negative cycle. Thus the spectra of $\Gamma$ and $G$ determine the negative girth of $\Gamma$. It is natural to ask how large the index of $\Gamma$ can be when its negative girth is given.

For a non-bipartite signed graph with all edges negative, the negative girth is just the odd girth of its underlying graph. Lin, Ning and Wu \cite{LNW} proved that among all non-bipartite triangle-free graphs of order $n$, the graph obtained by subdividing an edge of the balanced complete bipartite graph of order $n-1$ has the maximum spectral radius. For $k\geq2$ and $n\geq2k+9$, Lin and Guo \cite{LG} and independently Li, Sun and Yu \cite{LSY} determined the extremal non-bipartite graphs containing no odd cycle of length at most $2k+1$. Their extremal graph is obtained by subdividing one edge of the balanced complete bipartite graph of order $n-2k+1$ exactly $2k-1$ times. For related results on forbidden odd cycles, see \cite{ZFL}. Since $A(\Gamma)=-A(G)$ for the all-negative signing, the index of $\Gamma$ in this case is the negative of the least eigenvalue of $G$.

The largest eigenvalue of a signed graph with a given structure has received much attention. Koledin and Stani\'{c} \cite{connectedindex} studied the maximum index of connected signed graphs of given order, size and number of negative edges. Wang, Peng and Hou \cite{WPH} determined the maximum index of unbalanced signed graphs with a prescribed number of edges. Brunetti and Stani\'{c} \cite[Theorem 4.7]{unbalancedindex} proved that among all connected unbalanced signed graphs of order $n$, the complete graph with exactly one negative edge has the maximum index. Every triangle containing this edge is negative.

Let $\mathcal{C}_k^{-}$ be the set of all negative cycles of length $k$. Wang and Lin \cite{WL} proved that for $n\geq5$, the extremal $\mathcal{C}_4^{-}$-free unbalanced signed graph of order $n$ is obtained by identifying a vertex of a negative triangle with a vertex of an all-positive $K_{n-2}$. Xiong and Hou \cite{XZcycle} obtained the same extremal signed graph for $\mathcal{C}_k^{-}$-free unbalanced signed graphs when $4\leq k\leq\lfloor n/3\rfloor+1$. Wang, Hou and Huang \cite{WJJ} determined the maximum size and spectral radius of $\mathcal{C}_{2k+1}^{-}$-free unbalanced signed graphs for $3\leq k\leq n/10-1$.

Notice that the extremal signed graph in \cite{WL} still contains a negative triangle. To ensure that $g^-(\Gamma)\geq g$, one has to forbid all negative cycles of lengths $3,4,\ldots,g-1$. Wang, Hou and Li \cite{C3free} determined the maximum spectral radius among all connected $\mathcal{C}_3^{-}$-free unbalanced signed graphs. Cai and Zhou \cite{CZ} considered $(\mathcal{C}_3^{-}\cup\mathcal{C}_4^{-})$-free unbalanced signed graphs of order $n\geq6$. In these two cases, the extremal signed graphs are obtained by replacing the unique negative edge of a complete signed graph by a negative path of length two and three, respectively. This leads to the following problem.

\begin{prob}\label{problem}
What is the largest eigenvalue among all unbalanced signed graphs of order $n$ and negative girth $g$, where $3\leq g\leq n$?
\end{prob}

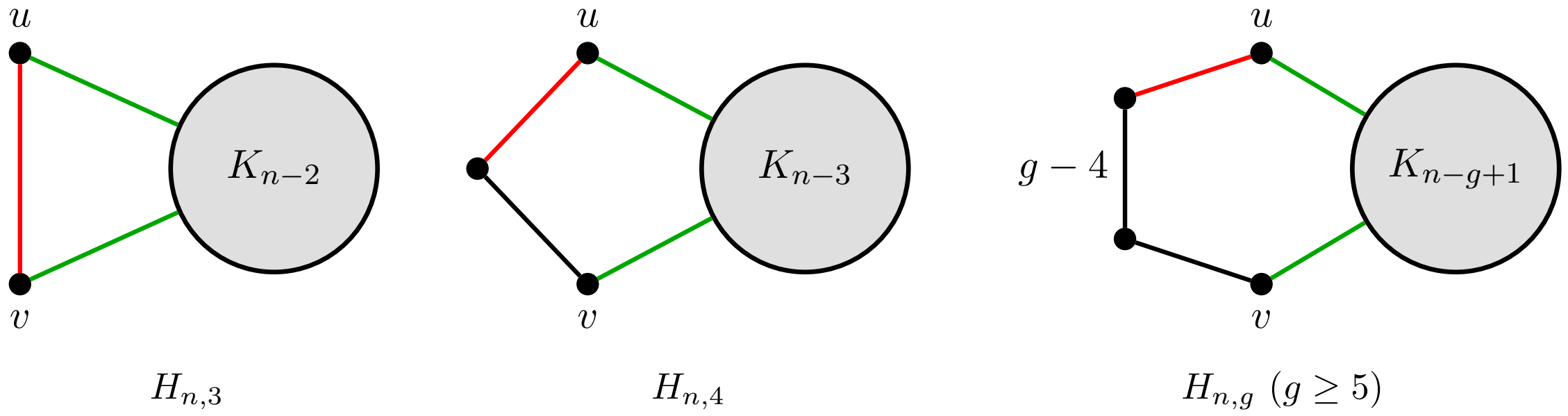
\begin{figure}[htbp!]
\centering
\begin{subfigure}[c]{0.28\linewidth}
\centering
\begin{tikzpicture}
\tikzstyle{every node}=[font=\small]
\node (K) at (1.40,0) [shape=circle,line width=1.26pt,draw,fill=gray!25,inner sep=1pt,minimum size=19.7mm] {$K_{n-2}$};
\node (u) at (-1.02,1.1) [shape=circle,draw,fill=black,inner sep=1pt,minimum size=2mm,label=above:$u$] {};
\node (v) at (-1.02,-1.1) [shape=circle,draw,fill=black,inner sep=1pt,minimum size=2mm,label=below:$v$] {};
\draw [green!65!black,line width=1.2pt] (u) to (K);
\draw [green!65!black,line width=1.2pt] (v) to (K);
\draw [red,line width=1.2pt] (u) to (v);
\end{tikzpicture}
\captionsetup{labelformat=empty}
\subcaption{$H_{n,3}$}
\end{subfigure}
\begin{subfigure}[c]{0.30\linewidth}
\centering
\begin{tikzpicture}
\tikzstyle{every node}=[font=\small]
\node (K) at (1.40,0) [shape=circle,line width=1.26pt,draw,fill=gray!25,inner sep=1pt,minimum size=19.7mm] {$K_{n-3}$};
\node (u) at (-0.67,1.1) [shape=circle,draw,fill=black,inner sep=1pt,minimum size=2mm,label=above:$u$] {};
\node (v) at (-0.67,-1.1) [shape=circle,draw,fill=black,inner sep=1pt,minimum size=2mm,label=below:$v$] {};
\draw [green!65!black,line width=1.2pt] (u) to (K);
\draw [green!65!black,line width=1.2pt] (v) to (K);
\node (w) at (-1.72,0) [shape=circle,draw,fill=black,inner sep=1pt,minimum size=2mm] {};
\draw [red,line width=1.2pt] (u) to (w);
\draw [black,line width=1.2pt] (w) to (v);
\end{tikzpicture}
\captionsetup{labelformat=empty}
\subcaption{$H_{n,4}$}
\end{subfigure}
\begin{subfigure}[c]{0.39\linewidth}
\centering
\begin{tikzpicture}
\tikzstyle{every node}=[font=\small]
\node (K) at (1.40,0) [shape=circle,line width=1.26pt,draw,fill=gray!25,inner sep=1pt,minimum size=19.7mm] {$K_{n-g+1}$};
\node (u) at (-0.45,1.1) [shape=circle,draw,fill=black,inner sep=1pt,minimum size=2mm,label=above:$u$] {};
\node (v) at (-0.45,-1.1) [shape=circle,draw,fill=black,inner sep=1pt,minimum size=2mm,label=below:$v$] {};
\draw [green!65!black,line width=1.2pt] (u) to (K);
\draw [green!65!black,line width=1.2pt] (v) to (K);
\node (x) at (-1.75,0.67) [shape=circle,draw,fill=black,inner sep=1pt,minimum size=2mm] {};
\node (y) at (-1.75,-0.67) [shape=circle,draw,fill=black,inner sep=1pt,minimum size=2mm] {};
\draw [red,line width=1.2pt] (u) to (x);
\draw [black,line width=1.2pt] (x) -- node[left] {$g-4$} (y);
\draw [black,line width=1.2pt] (y) to (v);
\end{tikzpicture}
\captionsetup{labelformat=empty}
\subcaption{$H_{n,g}$ $(g\geq5)$}
\end{subfigure}
\caption{The signed graph $H_{n,g}$ for $3\leq g\leq n$.}\label{fig2}
\end{figure}

Let $U\subseteq V(G)$. Reversing the sign of each edge with one end in $U$ and the other in $V(G)\setminus U$ is called a \emph{switching operation}. Two signed graphs on the same underlying graph are \emph{switching equivalent} if one can be obtained from the other by switching. Two signed graphs are \emph{switching isomorphic} if one is isomorphic to a switching of the other. Switching replaces $A(\Gamma)$ by $DA(\Gamma)D$, where $D$ is a diagonal matrix with diagonal entries in $\{-1,1\}$. Hence switching equivalent signed graphs have the same eigenvalues. Harary \cite{Harary} and Zaslavsky \cite{treepositive} showed that a signed graph is balanced if and only if it is switching equivalent to an all-positive signed graph.

For $3\leq g\leq n$, let $H_{n,g}$ be the signed graph obtained from an all-positive $K_{n-g+3}$ by replacing an edge $uv$ with a path $P$ of length $g-2$ having exactly one negative edge, as shown in Figure \ref{fig2}. The position of the negative edge on $P$ can be changed by switching at internal vertices of $P$. In Figure \ref{fig2}, each circle represents an all-positive complete graph, a red line represents a negative edge and a green line joining a vertex to a circle represents all possible positive edges between them. The black line labelled $g-4$ represents an all-positive path of length $g-4$. Clearly, every negative cycle of $H_{n,g}$ contains $P$ and the shortest path from $v$ to $u$ in $H_{n,g}-E(P)$ has length two. Thus $g^-(H_{n,g})=g$.

In this paper, we give an answer to Problem \ref{problem} as follows.

\begin{theorem}\label{main}
Let $\Gamma=(G,\sigma)$ be an unbalanced signed graph of order $n$ and negative girth $g$, where $3\leq g\leq n$. Then
$$\lambda_1(\Gamma)\leq\lambda_1(H_{n,g}),$$
with equality if and only if $\Gamma$ is switching isomorphic to $H_{n,g}$ (see Figure \ref{fig2}).
\end{theorem}

\begin{remark}
\rm By Lemma \ref{bound}, $\lambda_1(H_{n,g+1})<\lambda_1(H_{n,g})$ for $3\leq g<n$. Thus Theorem \ref{main} also holds if the negative girth of $\Gamma$ is at least $g$. Equivalently, for $4\leq g\leq n$, if an unbalanced signed graph $\Gamma$ of order $n$ satisfies $\lambda_1(\Gamma)\geq\lambda_1(H_{n,g})$, then $\Gamma$ contains a negative cycle of length less than $g$ unless $\Gamma$ is switching isomorphic to $H_{n,g}$.
\end{remark}

\section{The largest eigenvalue of the signed graph \texorpdfstring{$H_{n,g}$}{H(n,g)}}
In this section, we first give bounds on $\lambda_1(H_{n,g})$, which will be used in the proof of Theorem \ref{main}. Then we determine a polynomial of degree $\lceil g/2\rceil$ whose largest root is $\lambda_1(H_{n,g})$ for $n>g$.

\begin{lemma}\label{bound}
Let $3\leq g\leq n$. Then

$(i)$ $\lambda_1(H_{n,n})=2\cos\frac{\pi}{n}$.

$(ii)$ If $g<n$, then $n-g+1<\lambda_1(H_{n,g})<n-g+2$.
\end{lemma}
\renewcommand\proofname{\bf Proof}
\begin{proof}
$(i)$ Note that $H_{n,n}$ is a negative cycle of length $n$. Without loss of generality, assume that $v_nv_1$ is its unique negative edge, where $v_1v_2\cdots v_nv_1$ is the cycle. For each root $\zeta$ of $\zeta^n=-1$, we have
$$A(H_{n,n})(1,\zeta,\ldots,\zeta^{n-1})^{\top}=(\zeta+\zeta^{-1})(1,\zeta,\ldots,\zeta^{n-1})^{\top}.$$
Since these $n$ vectors are linearly independent, the eigenvalues of $H_{n,n}$ are $2\cos\frac{(2i-1)\pi}{n}$, $1\leq i\leq n$. Hence $(i)$ holds.

$(ii)$ Let $r=n-g$ and $\lambda=\lambda_1(H_{n,g})$. Denote by $Q$ the set of $r+1$ vertices of $H_{n,g}$ outside $P$. Clearly, $Q\cup\{u\}$ induces an all-positive $K_{r+2}$. Let $y$ be its characteristic vector. By the Rayleigh principle, we have
$$\lambda\geq\frac{y^{\top}A(H_{n,g})y}{y^{\top}y}=\frac{(r+2)(r+1)}{r+2}=r+1.$$
If $\lambda=r+1$, then $y$ is an eigenvector of $A(H_{n,g})$ corresponding to $\lambda$. However, $y_v=0$ and
$$(A(H_{n,g})y)_v=\begin{cases}
r,&\text{if }g=3,\\
r+1,&\text{if }g\geq4,
\end{cases}$$
a contradiction. Thus $\lambda>r+1$.

Let $x$ be an eigenvector of $A(H_{n,g})$ corresponding to $\lambda$ and let $|x_i|=\max\{|x_j|:1\leq j\leq n\}$. Since the maximum degree of $H_{n,g}$ is $r+2$, we have
$$\lambda|x_i|\leq\sum_{v_j\sim v_i}|x_j|\leq(r+2)|x_i|.$$
If $\lambda=r+2$, then $|x_j|=|x_i|$ and $\sigma(v_iv_j)x_j=x_i$ for each $v_j\sim v_i$. Since $H_{n,g}$ is connected, applying the same argument to each neighbour of $v_i$ and continuing in this way, we have $\sigma(v_sv_t)x_t=x_s$ for every edge $v_sv_t$. Switching at the vertices with negative entries of $x$ makes all edges positive, contradicting the fact that $H_{n,g}$ is unbalanced. Hence $(ii)$ holds.
\end{proof}

\begin{lemma}\label{polynomial}
Let $3\leq g<n$, $r=n-g$ and $m=\lfloor(g-1)/2\rfloor$. Put $\delta=0$ if $g$ is even and $\delta=1$ if $g$ is odd. Let
$$q_0(z)=1,\quad q_1(z)=z+\delta,\quad q_i(z)=zq_{i-1}(z)-q_{i-2}(z)\quad(i\geq2).$$
Then $\lambda_1(H_{n,g})$ is the unique root of
$$(z-r)q_m(z)-2(r+1)q_{m-1}(z)=0$$
in the interval $(2,+\infty)$.
\end{lemma}
\begin{proof}
Let $\lambda=\lambda_1(H_{n,g})$. By Lemma \ref{bound}$(ii)$, $\lambda>r+1\geq2$. Suppose that $P=u_1u_2\cdots u_{g-1}$, where $u_1=u$ and $u_{g-1}=v$. Without loss of generality, let $u_{g-2}v$ be the unique negative edge of $H_{n,g}$. By switching at $v$, all edges of $P$ become positive and all edges joining $v$ to $Q$ become negative.

Let $x$ be an eigenvector corresponding to $\lambda$ after switching. Denote by $y_i$ the entry of $x$ corresponding to $u_i$. For any $w\in Q$, we have
$$(\lambda+1)x_w=\sum_{z\in Q}x_z+y_1-y_{g-1}.$$
Thus all vertices in $Q$ have the same entry, say $a$. By letting $y_0=(r+1)a$ and $y_g=-(r+1)a$, the eigenvalue equations at the vertices of $Q$ and $P$ can be written as
\begin{equation}\label{eigen}
(\lambda-r)a=y_1-y_{g-1},\qquad
\lambda y_i=y_{i-1}+y_{i+1}\quad (1\leq i\leq g-1).
\end{equation}
For fixed $y_0$ and $y_g$, the recurrence in (\ref{eigen}) has at most one solution. Otherwise, let $z_i$ be the difference of two solutions and choose $j$ such that $|z_j|=\max_{0\leq i\leq g}|z_i|>0$. As $z_0=z_g=0$, we have $1\leq j\leq g-1$ and
$$\lambda|z_j|=|z_{j-1}+z_{j+1}|\leq2|z_j|,$$
a contradiction. In particular, $a\neq0$, since otherwise $y_i=0$ for all $i$.

Note that $-y_{g-i}$ and $y_i$ satisfy the same recurrence with the same boundary values. It follows that $y_{g-i}=-y_i$ and
$$y_1=\frac{\lambda-r}{2}a.$$
Moreover, $\max\{|y_i|:1\leq i\leq g-1\}$ is attained only at the two ends of $P$. Otherwise, the eigenvalue equation at an internal vertex attaining the maximum would give $\lambda\leq2$.

If $g=2m+2$, then $y_{m+1}=0$. If $g=2m+1$, then $y_{m+1}=-y_m$. Thus in both cases
$$y_{m-1}=\lambda y_m-y_{m+1}=(\lambda+\delta)y_m.$$
By (\ref{eigen}), we obtain successively that $y_{m-i}=q_i(\lambda)y_m$ for $0\leq i\leq m$. Hence
$$(r+1)a=q_m(\lambda)y_m,\qquad
\frac{\lambda-r}{2}a=q_{m-1}(\lambda)y_m.$$
Since $a\neq0$, we have
\begin{equation}\label{ratio}
\lambda-r=2(r+1)\frac{q_{m-1}(\lambda)}{q_m(\lambda)}.
\end{equation}

It remains to show the uniqueness of the root in $(2,+\infty)$. For $z>2$, let $R_i(z)=q_{i-1}(z)/q_i(z)$. Then
$$R_1(z)=\frac{1}{z+\delta},\qquad R_i(z)=\frac{1}{z-R_{i-1}(z)}\quad(i\geq2).$$
Clearly, $0<R_1(z)<1$ and $R_1(z)$ is strictly decreasing. If $0<R_{i-1}(z)<1$ and $R_{i-1}(z)$ is strictly decreasing, then $z-R_{i-1}(z)>1$ and is strictly increasing. By induction, each $R_i(z)$ is well defined and strictly decreasing in $(2,+\infty)$. Thus $z-r=2(r+1)R_m(z)$ has at most one root in this interval. The result follows from (\ref{ratio}).
\end{proof}

Let $f_i(z)$ be the characteristic polynomial of the path of order $i$, where $f_{-1}(z)=0$ and $f_0(z)=1$. Since $f_i(z)=zf_{i-1}(z)-f_{i-2}(z)$, it follows from (\ref{eigen}) that $y_{i+1}=f_i(\lambda)y_1-f_{i-1}(\lambda)y_0$. Taking $i=g-1$ and noting that $y_g=-y_0$, we obtain another equation for $\lambda_1(H_{n,g})$,
$$(z-r)f_{g-1}(z)-2(r+1)(f_{g-2}(z)-1)=0.$$
Conversely, for any root $z>2$ of this equation, set $y_0=r+1$, $y_1=(z-r)/2$ and $y_{i+1}=zy_i-y_{i-1}$. Then $y_g=-y_0$. As in the proof of Lemma \ref{polynomial}, we have $y_{g-i}=-y_i$, and hence (\ref{ratio}) holds with $z$ in place of $\lambda$. Thus the two equations have the same unique root greater than $2$.

By Lemma \ref{polynomial}, for $n>g$ and $g=3,4$, we have
$$\lambda_1(H_{n,3})=\frac{n-4+\sqrt{(n-2)(n+6)}}{2},\qquad
\lambda_1(H_{n,4})=\frac{n-4+\sqrt{n^2-8}}{2}.$$
For $g=5,6$ and $n>g$, $\lambda_1(H_{n,5})$ and $\lambda_1(H_{n,6})$ are the largest roots of
$$z^3-(n-6)z^2-3(n-4)z-n+3=0$$
and
$$z^3-(n-6)z^2-(2n-9)z+n-6=0,$$
respectively. The first equation agrees with that in \cite{CZ}.

We now give an example to illustrate the effect of moving one edge. Let $F_{a,b}$ be obtained from an all-positive $K_4$ and a disjoint path $z_1z_2z_3z_4$ by joining $z_1$ to $a$ vertices of $K_4$ and $z_4$ to the remaining $b$ vertices by positive edges, where $a+b=4$ and $ab>0$. Let $z_2z_3$ be the unique negative edge. Both $F_{2,2}$ and $F_{3,1}$ have negative girth six and thirteen edges. Moreover, $F_{3,1}$ is isomorphic to a signing of $H_{8,6}$ with its negative edge on $P$.

Let $\ell$ be the minimum number of edges whose deletion makes a signed graph $\Gamma$ balanced and $\omega_b$ the largest order of a balanced complete subgraph. Kannan and Pragada \cite[Theorem 3.3]{KP} proved that
$$\lambda_1^2(\Gamma)\leq2(|E(G)|-\ell)\left(1-\frac{1}{\omega_b}\right).$$
Since $\ell=1$ and $\omega_b=4$ for both signed graphs, this gives the same upper bound $\sqrt{18}$.

Let $\lambda=\lambda_1(F_{2,2})$ and let $x$ be a corresponding eigenvector. As in the proof of Lemma \ref{bound}$(ii)$, $\lambda>3$. Since every vertex outside $K_4$ has degree at most three, an entry of maximum absolute value $M$ is attained in $K_4$. We may assume that this entry is $M$. If $S$ is the sum of the four entries in $K_4$, then $\lambda M\leq S-M+M=S$. Since $S>3M$, all four entries are positive. There is an automorphism of order two which reverses the path and interchanges the two pairs of vertices in $K_4$. Adding $x$ to its image under this automorphism and normalizing, we obtain a unit eigenvector, still denoted by $x$, with $x_{z_1}=x_{z_4}$.

Let $s$ be a neighbour of $z_4$ in $K_4$. Moving $sz_4$ to $sz_1$ gives $F_{3,1}$. By the Rayleigh principle,
$$\begin{aligned}
\lambda_1(F_{3,1})-\lambda_1(F_{2,2})&\geq x^{\top}A(F_{3,1})x-x^{\top}A(F_{2,2})x\\
&=2x_s(x_{z_1}-x_{z_4})=0.
\end{aligned}$$
If equality holds, $x$ is also an eigenvector of $A(F_{3,1})$ corresponding to $\lambda_1(F_{3,1})$. Comparing the two eigenvalue equations at $z_1$, we have $x_s=0$, a contradiction. Hence $\lambda_1(F_{2,2})<\lambda_1(F_{3,1})=2+\sqrt{3}$, where the last equality follows from Lemma \ref{polynomial}.

The same argument will be used in the proof of Theorem \ref{main}. In fact, the proof shows that if $g<n$ and $\lambda_1(\Gamma)>n-g+1$, then either $\Gamma$ is switching isomorphic to $H_{n,g}$ or, after switching, one can increase the index without changing the negative girth by deleting a negative edge, adding a positive edge or moving one end of a positive edge.

\section{Proof of Theorem \ref{main}}
We first give two lemmas which are needed in the proof of Theorem \ref{main}.

\begin{lemma}{\bf  ( \cite{SGX,Stan})}\label{Nonnegative}
Let $\Gamma$ be a signed graph. Then there exists a signed graph $\Gamma^{\prime}$ switching equivalent to $\Gamma$ such that   $A(\Gamma^{\prime})$ has a non-negative eigenvector corresponding to $\lambda_{1}(\Gamma^{\prime})$.
\end{lemma}

\begin{lemma}{\bf (\cite[Proposition 3.2]{treepositive})}\label{remaincycle}
 Two signed graphs with the same underlying graph are switching equivalent
 if and only if they have the same set of positive cycles.
\end{lemma}

We also need the following property of a shortest negative cycle.

\begin{lemma}\label{neighbours}
Let $\mathscr{C}$ be a shortest negative cycle of an unbalanced signed graph $\Gamma$. Then $\mathscr{C}$ is an induced cycle and each vertex outside $\mathscr{C}$ has at most three neighbours on $\mathscr{C}$. Moreover, all these neighbours lie on a subpath of $\mathscr{C}$ of length at most two.
\end{lemma}
\begin{proof}
If $\mathscr{C}$ has a chord, then the chord divides $\mathscr{C}$ into two shorter cycles. Since the product of the signs of these two cycles is negative, one of them is negative, a contradiction.

Suppose that $w\notin V(\mathscr{C})$ has $k\geq2$ neighbours on $\mathscr{C}$. These $k$ vertices divide $\mathscr{C}$ into $k$ paths of lengths $\ell_1,\ell_2,\ldots,\ell_k$ in cyclic order. Joining the two ends of each path to $w$, we obtain $k$ cycles. Since each edge joining $w$ to $\mathscr{C}$ occurs twice, the product of the signs of these $k$ cycles is negative. Without loss of generality, assume that the cycle of length $\ell_1+2$ is negative. Let $g$ be the length of $\mathscr{C}$. Then $\ell_1+2\geq g$ and
$$k-1\leq\ell_2+\cdots+\ell_k=g-\ell_1\leq2.$$
Thus $k\leq3$ and all the neighbours of $w$ on $\mathscr{C}$ lie on the subpath of length $g-\ell_1$.
\end{proof}

By Lemma \ref{neighbours}, if $\Gamma$ has order $n$ and negative girth $g$, then
$$|E(G)|\leq g+3(n-g)+\binom{n-g}{2}=\binom{n-g+3}{2}+g-3.$$
Both $F_{2,2}$ and $F_{3,1}$ in Section 2 attain this bound for $n=8$ and $g=6$, although their indices are different.

Now, we are in a position to give the proof of Theorem \ref{main}.
\renewcommand\proofname{\bf Proof of Theorem \ref{main}}
\begin{proof}
Suppose that $\Gamma=(G,\sigma)$ has the maximum index among all unbalanced signed graphs of order $n$ and negative girth $g$. We shall show that $\Gamma$ is switching isomorphic to $H_{n,g}$. If $n=g$, then $G$ is a cycle by Lemma \ref{neighbours}. Since both $\Gamma$ and $H_{n,n}$ are negative cycles of length $n$, the result follows from Lemma \ref{remaincycle}. In the following, we assume that $n>g$ and let $r=n-g$.

By Lemma \ref{Nonnegative}, there exists a signed graph $\Gamma^{\prime}=(G,\sigma^{\prime})$ switching equivalent to $\Gamma$ such that $A(\Gamma^{\prime})$ has a non-negative eigenvector corresponding to $\lambda_1(\Gamma^{\prime})$. By Lemma \ref{remaincycle}, $\Gamma^{\prime}$ is also unbalanced and $g^-(\Gamma^{\prime})=g$. Furthermore, $\lambda_1(\Gamma^{\prime})=\lambda_1(\Gamma)$. Set $V(\Gamma^{\prime})=\{v_1,v_2,\ldots,v_n\}$ and let $x=(x_1,x_2,\ldots,x_n)^{\top}$ be a non-negative unit eigenvector of $A(\Gamma^{\prime})$ corresponding to $\lambda_1(\Gamma^{\prime})$, where $x_i$ corresponds to $v_i$ for $1\leq i\leq n$. For a vertex $w$, we also write $x_w$ for the entry of $x$ corresponding to $w$.

Since $H_{n,g}$ is an unbalanced signed graph of order $n$ and negative girth $g$, by Lemma \ref{bound}$(ii)$, we have
$$\lambda=\lambda_1(\Gamma^{\prime})=x^{\top}A(\Gamma^{\prime})x\geq\lambda_1(H_{n,g})>r+1.$$
Let $N_{\Gamma^{\prime}}(w)$ denote the set of neighbours of $w$ in $\Gamma^{\prime}$. Choose $t\in V(\Gamma^{\prime})$ such that $x_t=\max\{x_1,x_2,\ldots,x_n\}$. We now give several claims on the structure of $\Gamma^{\prime}$.

\begin{claim}\label{degree}
$d_{\Gamma^{\prime}}(t)=r+2$. Moreover, $\sigma^{\prime}(tw)=1$ and $x_w>0$ for each $w\in N_{\Gamma^{\prime}}(t)$.
\end{claim}
\begin{proof}[\bf Proof]
Let $\mathscr{C}_0$ be a shortest negative cycle of $\Gamma^{\prime}$. By Lemma \ref{neighbours}, each vertex on $\mathscr{C}_0$ has degree at most $2+r$ and each vertex outside $\mathscr{C}_0$ has degree at most $3+(r-1)$. Therefore,
$$(r+1)x_t<\lambda x_t=\sum_{w\in N_{\Gamma^{\prime}}(t)}\sigma^{\prime}(tw)x_w
\leq d_{\Gamma^{\prime}}(t)x_t\leq(r+2)x_t.$$
Thus $d_{\Gamma^{\prime}}(t)=r+2$. If $\sigma^{\prime}(tw)=-1$ or $x_w=0$ for some $w\in N_{\Gamma^{\prime}}(t)$, then $\lambda x_t\leq(r+1)x_t$, a contradiction. So Claim \ref{degree} holds.
\end{proof}
\begin{claim}\label{through}
$\Gamma^{\prime}$ contains a negative cycle of length $g$ passing through $t$.
\end{claim}
\begin{proof}[\bf Proof]
If $t\in V(\mathscr{C}_0)$, then the result holds. Suppose that $t\notin V(\mathscr{C}_0)$. Since $t$ has at most $r-1$ neighbours outside $\mathscr{C}_0$, by Claim \ref{degree} and Lemma \ref{neighbours}, $t$ has exactly three consecutive neighbours on $\mathscr{C}_0$, say $a,b,c$. If $g=3$, then $t$ and the two ends of a negative edge of $\mathscr{C}_0$ induce a negative triangle by Claim \ref{degree}. If $g\geq4$, then $tabt$ and $tbct$ are positive triangles. By Claim \ref{degree}, both $ab$ and $bc$ are positive edges. Replacing $abc$ by $atc$ in $\mathscr{C}_0$, we obtain a negative cycle of length $g$ passing through $t$. Thus Claim \ref{through} holds.
\end{proof}
By Claim \ref{through}, let $\mathscr{C}$ be a shortest negative cycle containing $t$ and let $a,c$ be the two neighbours of $t$ on $\mathscr{C}$. Set
$$U=V(\Gamma^{\prime})\setminus V(\mathscr{C}),\qquad D=U\cup\{a,t,c\}.$$
Since $\mathscr{C}$ is induced and $d_{\Gamma^{\prime}}(t)=r+2$, we have $N_{\Gamma^{\prime}}(t)=U\cup\{a,c\}$. By Claim \ref{degree}, $x_w>0$ for each $w\in D$.

\begin{claim}\label{allnegative}
$\mathscr{C}$ contains all negative edges of $\Gamma^{\prime}$.
\end{claim}
\begin{proof}[\bf Proof]
Otherwise, assume that $sw$ is a negative edge of $\Gamma^{\prime}$ and $sw\notin E(\mathscr{C})$. Since $\mathscr{C}$ is induced, without loss of generality, assume that $s\in U$. Let $\Gamma^{\ast}$ be the signed graph obtained from $\Gamma^{\prime}$ by deleting $sw$. Clearly, $g^-(\Gamma^{\ast})=g$ as $\mathscr{C}$ is still a negative cycle of $\Gamma^{\ast}$. By the Rayleigh principle, we have
$$\begin{aligned}
\lambda_1(\Gamma^{\ast})-\lambda_1(\Gamma^{\prime})
&\geq x^{\top}A(\Gamma^{\ast})x-x^{\top}A(\Gamma^{\prime})x\\
&=2x_sx_w\geq0.
\end{aligned}$$
If $\lambda_1(\Gamma^{\ast})=\lambda_1(\Gamma^{\prime})$, then $x$ is also an eigenvector of $A(\Gamma^{\ast})$ corresponding to $\lambda_1(\Gamma^{\ast})$. Comparing the eigenvalue equations at $w$, we obtain
$$\lambda_1(\Gamma^{\ast})x_w=\lambda_1(\Gamma^{\prime})x_w+x_s,$$
which implies that $x_s=0$, a contradiction. Hence $\lambda_1(\Gamma^{\ast})>\lambda_1(\Gamma^{\prime})$, a contradiction.
\end{proof}
If $g=3$, then $ac$ is the unique negative edge of $\Gamma^{\prime}$ by Claims \ref{degree} and \ref{allnegative}. Since $D=V(\Gamma^{\prime})$, all entries of $x$ are positive. If $v_i\nsim v_j$, then adding a positive edge $v_iv_j$ preserves the negative triangle $\mathscr{C}$ and increases the Rayleigh quotient at $x$ by $2x_ix_j>0$, a contradiction. Thus $G=K_n$ and $\Gamma^{\prime}$ is isomorphic to $H_{n,3}$.

In the following, assume that $g\geq4$. Then $a\nsim c$ and all edges of $\Gamma^{\prime}[D]$ are positive. Suppose that
$$\mathscr{C}=tap_1p_2\cdots p_kct,\quad\text{where } k=g-3.$$
For each $s\in U$, we have $s\sim t$. By Lemma \ref{neighbours}, the neighbours of $s$ on $\mathscr{C}$ lie on a subpath of length at most two containing $t$. Thus $s$ can only be adjacent to $p_1$ or $p_k$ among $p_1,p_2,\ldots,p_k$. If $k\geq2$, then $s$ cannot be adjacent to both $p_1$ and $p_k$, since $t,p_1,p_k$ are not three consecutive vertices on $\mathscr{C}$.

For $k\geq2$, let
$$L=\{a\}\cup(N_{\Gamma^{\prime}}(p_1)\cap U),\qquad
R=\{c\}\cup(N_{\Gamma^{\prime}}(p_k)\cap U).$$
For $k=1$, without loss of generality, assume that $ap_1$ is positive and $cp_1$ is negative. In this case, let $L=\{a\}\cup(N_{\Gamma^{\prime}}(p_1)\cap U)$ and $R=\{c\}$. Set $B=D\setminus(L\cup R)$. Clearly,  in both cases, $L\cap R=\emptyset$ and $t\in B$.
\begin{claim}\label{missing}
$\Gamma^{\prime}[D]$ is obtained from an all-positive $K_{r+3}$ by deleting all edges between $L$ and $R$.
\end{claim}
\begin{proof}[\bf Proof]
\begin{figure}[!htb]
\centering
\begin{tikzpicture}[sg]
\begin{scope}
 \fill[bg] (-4.99,.05) rectangle (4.99,2.50);
 \node[groupname] at (-4.63,2.14) {$D$};
 \fill[side] (-4.20,.24) rectangle (-1.98,1.58);
 \fill[side] (1.98,.24) rectangle (4.20,1.58);
 \fill[middle] (-.70,1.02) rectangle (.70,2.33);
 \node[groupname] at (-3.09,1.31) {$L$};
 \node[groupname] at (3.09,1.31) {$R$};
 \node[text=groupedge] at (0,2.11) {$B$};
 \coordinate (t) at (0,1.32);
 \coordinate (a) at (-3.72,.69); \coordinate (u) at (-2.46,.69);
 \coordinate (v) at (2.46,.69); \coordinate (c) at (3.72,.69);
 \coordinate (p1) at (-3.09,-1.01); \coordinate (p2) at (-1.03,-1.01);
 \coordinate (p3) at (1.03,-1.01);  \coordinate (p4) at (3.09,-1.01);
 \draw[sgedge] (t)--(a)--(p1)--(u)--(t)--(v)--(p4)--(c)--(t)
            (p1)--(p2) (p3)--(p4);
 \sgneg{p2}{p3}
 \foreach \q in {a,u,t,v,c,p1,p2,p3,p4}{\sgdot{\q}}
 \node[above=3.4pt] at (t) {$t$};
 \node[left=3.8pt] at (a) {$a$}; \node[right=3.8pt] at (c) {$c$};
 \node[below right=2.7pt] at (u) {$u$}; \node[below left=2.7pt] at (v) {$v$};
 \foreach \i in {1,2,3,4}{\node[below=3.6pt] at (p\i) {$p_{\i}$};}
 \node at (0,-2.04) {$(a)\quad g=7$};
\end{scope}
\begin{scope}[xshift=7.91cm]
 \fill[bg] (-2.48,.05) rectangle (2.48,2.50);
 \node[groupname] at (-2.16,2.14) {$D$};
 \fill[side] (-2.30,.24) rectangle (-.33,1.58);
 \fill[side] (1.09,.24) rectangle (2.22,1.58);
 \fill[middle] (-.29,1.02) rectangle (.89,2.33);
 \node[groupname] at (-1.33,1.31) {$L$};
 \node[groupname] at (1.66,1.31) {$R$};
 \node[text=groupedge] at (.3,2.11) {$B$};
 \coordinate (t) at (.30,1.32); \coordinate (a) at (-1.85,.69);
 \coordinate (u) at (-.72,.69); \coordinate (c) at (1.61,.69);
 \coordinate (q) at (0,-1.01);
 \draw[sgedge] (t)--(a)--(q)--(u)--(t)--(c);
 \draw[sgred] (q)--node[below right=0pt,text=neg,font=\footnotesize] {$-$} (c);
 \foreach \z in {a,t,c,u,q}{\sgdot{\z}}
 \node[above=3.4pt] at (t) {$t$};
 \node[left=3.8pt] at (a) {$a$}; \node[right=3.8pt] at (c) {$c$};
 \node[below left=2.2pt] at (u) {$u$};
 \node[below=3.6pt] at (q) {$p_1$};
 \node at (0,-2.04) {$(b)\quad g=4$};
\end{scope}
\end{tikzpicture}
\caption{The partition of $D$ in Claim~\ref{missing}. Only the edges used in the argument are shown. In $(a)$, $ap_1u$ is positive and $up_1p_2p_3p_4v$ is negative. In $(b)$, the negative path is $up_1c$.}\label{fig:partition}
\end{figure}
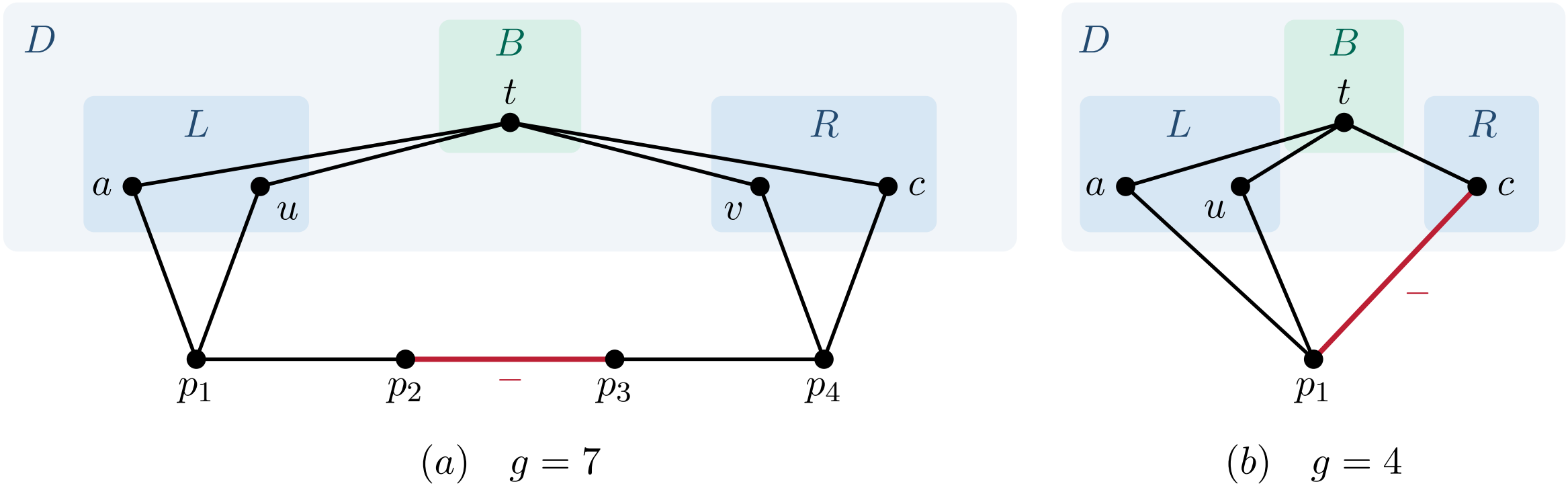

We first show that all edges joining $p_1$ to $L$ have the same sign. For $k=1$, this follows from Claim \ref{allnegative} and the choice of $a$. For $k\geq2$ and take $u\in L\setminus\{a\}$. The cycle $tap_1ut$ has length $4<g$, so it is positive. Since $ta$ and $tu$ are positive, we have
\[
 1=\sigma'(ta)\sigma'(ap_1)\sigma'(p_1u)\sigma'(ut)
  =\sigma'(ap_1)\sigma'(p_1u).
\]
Thus $\sigma'(up_1)=\sigma'(ap_1)$ for every $u\in L$. Applying the same argument to $tcp_kvt$ for $v\in R\setminus\{c\}$ gives $\sigma'(p_kv)=\sigma'(p_kc)$ for every $v\in R$ (see Figure~\ref{fig:partition}). 
Hence, for $u\in L$ and $v\in R$, the path $P_{uv}=up_1\cdots p_kv$ satisfies
\begin{equation}\label{longpath}
 \sigma'(P_{uv})=\sigma'(ap_1\cdots p_kc)=-1,\qquad
 |E(P_{uv})|=1+(k-1)+1=g-2.
\end{equation}
If $uv$ were an edge, it would be positive, since $u,v\in D$. It would close $P_{uv}$ to a negative cycle of length $g-1$. Hence there is no edge between $L$ and $R$.  In Figure~\ref{fig:partition}$(a)$, for instance, returning from $v$ to $u$ via $t$ gives a negative $7$-cycle. Using $uv$ instead would give a negative $6$-cycle.



Next, suppose that $v_i\nsim v_j$ for some distinct vertices $v_i,v_j\in L\cup B$ or $v_i,v_j\in R\cup B$. Let $\Gamma^{\ast}$ be the signed graph obtained from $\Gamma^{\prime}$ by adding a positive edge $v_iv_j$. We shall show that $g^-(\Gamma^{\ast})=g$.

Let $\mathscr{C}^{\ast}$ be a negative cycle of $\Gamma^{\ast}$. Since all edges in $\Gamma^{\ast}[D]$ are positive and the vertices outside $D$ induce a path, $\mathscr{C}^{\ast}$ cannot lie entirely in $D$ or entirely outside $D$.   Recall that  $N_{\Gamma^{\prime}}(t)=U\cup\{a,c\}$ and  any shortest negative cycle is an induced subgraph of $\Gamma^{\prime}$. Then there is no edge between $D$
 and $\{p_2,\ldots,p_{k-1}\}$ (see  Figure~\ref{fig:partition}).  Thus, $\mathscr{C}^{\ast}$ contains at least one of $p_1$ and $p_k$. We claim that $\mathscr{C}^{\ast}$ contains both $p_1$ and $p_k$. Otherwise, assume that $\mathscr{C}^{\ast}$ contains only $p_1$. Then $\{p_2,\ldots,p_{k}\}\cap V(\mathscr{C}^{\ast})=\emptyset$. Since all edges joining $p_1$ to $L$ and joining $p_k$ to $r$ have the same sign and all edges of $\Gamma^{\prime}[D]$ are positive, $\mathscr{C}^{\ast}$ is positive, a contradiction.  Thus, $\mathscr{C}^{\ast}$ contains both $p_1$ and $p_k$. Furthermore, if $\mathscr{C}^{\ast}$ does not  contain the path $P_{uv}=up_1\cdots p_kv$ with $u\in L$ and $v\in R$, then obviously $\mathscr{C}^{\ast}$ is positive, a contradiction. Hence, $\mathscr{C}^{\ast}$ must contain $P_{uv}.$   As $u\nsim v$, we have \[
 |E(\mathscr C^*)|\geq |E(P_{uv})|+2=(g-2)+2=g.
\]
Note that $\mathscr{C}$ is still a negative cycle of length $g$ in $\Gamma^{\ast}$. Thus $g^-(\Gamma^{\ast})=g$. By the Rayleigh principle, we obtain
$$\begin{aligned}
\lambda_1(\Gamma^{\ast})-\lambda_1(\Gamma^{\prime})
&\geq x^{\top}A(\Gamma^{\ast})x-x^{\top}A(\Gamma^{\prime})x\\
&=2x_ix_j>0,
\end{aligned}$$
a contradiction. Thus Claim \ref{missing} holds.
\end{proof}
\begin{figure}[htbp!]
\centering
\begin{subfigure}[c]{0.48\linewidth}
\centering
\begin{tikzpicture}
\tikzstyle{every node}=[font=\small]
\foreach \i/\x in {L/-2.55,B/0,R/2.55}{
\node (\i) at (\x,0) [shape=circle,line width=1.26pt,draw,fill=gray!25,inner sep=1pt,minimum size=15mm] {$\i$};}
\foreach \i/\x in {1/-2.55,2/-.85,3/.85,4/2.55}{
\node (p\i) at (\x,-2.0) [shape=circle,draw,fill=black,inner sep=1pt,minimum size=2mm,label=below:$p_{\i}$] {};}
\draw [green!65!black,line width=1.2pt] (L) to (B);
\draw [green!65!black,line width=1.2pt] (B) to (R);
\draw [green!65!black,line width=1.2pt] (L) to (p1);
\draw [green!65!black,line width=1.2pt] (R) to (p4);
\draw [black,line width=1.2pt] (p1) to (p2);
\draw [red,line width=1.2pt] (p2) to (p3);
\draw [black,line width=1.2pt] (p3) to (p4);
\end{tikzpicture}
\captionsetup{labelformat=empty}
\subcaption{$g=7$}
\end{subfigure}
\begin{subfigure}[c]{0.48\linewidth}
\centering
\begin{tikzpicture}
\tikzstyle{every node}=[font=\small]
\node (L) at (-2.55,0) [shape=circle,line width=1.26pt,draw,fill=gray!25,inner sep=1pt,minimum size=15mm] {$L$};
\node (B) at (0,0) [shape=circle,line width=1.26pt,draw,fill=gray!25,inner sep=1pt,minimum size=15mm] {$B$};
\node (c) at (2.55,0) [shape=circle,draw,fill=black,inner sep=1pt,minimum size=2mm,label=above:$c$] {};
\node (p) at (0,-2.0) [shape=circle,draw,fill=black,inner sep=1pt,minimum size=2mm,label=below:$p_1$] {};
\draw [green!65!black,line width=1.2pt] (L) to (B);
\draw [green!65!black,line width=1.2pt] (B) to (c);
\draw [green!65!black,line width=1.2pt] (L) to (p);
\draw [red,line width=1.2pt] (c) to (p);
\end{tikzpicture}
\captionsetup{labelformat=empty}
\subcaption{$g=4$}
\end{subfigure}
\caption{Two signed graphs illustrating Claim \ref{missing} for $g=7$ and $g=4$.}\label{fig45}
\end{figure}
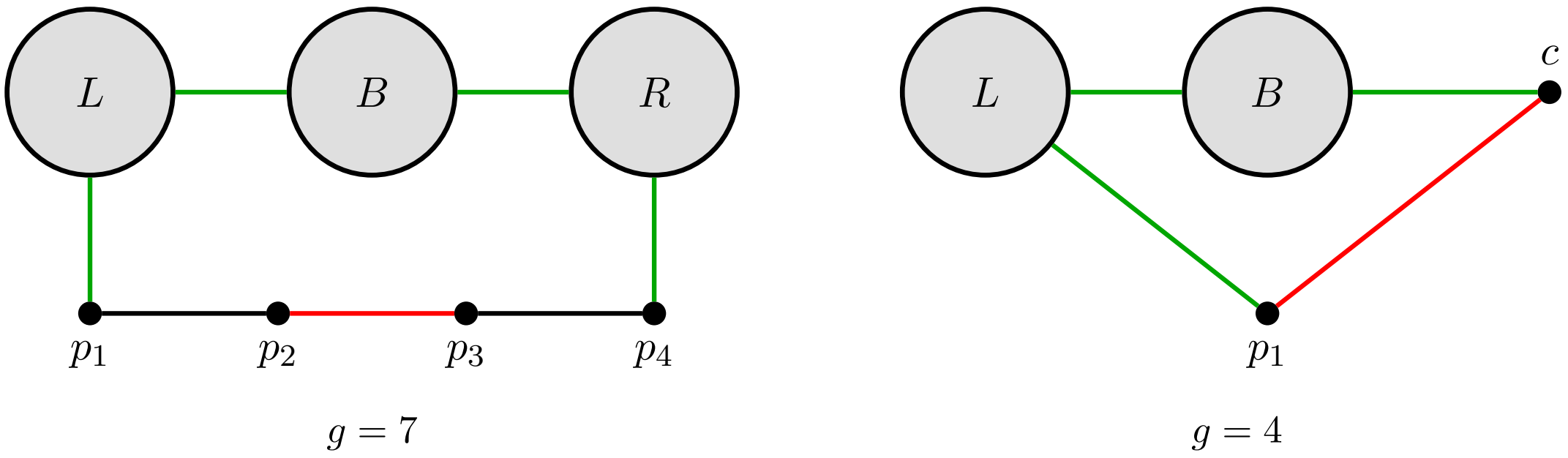

By Claim \ref{missing}, $L\cup B$ and $R\cup B$ induce two all-positive complete graphs with common vertex set $B$ (see Figure \ref{fig45}, where a green line between two circles represents all possible positive edges between the two sets). We shall prove that $L=\{a\}$ and $R=\{c\}$.

\begin{claim}\label{move}
If $|L|\geq2$, then $x_{p_1}>x_j$ for each $v_j\in R$. If $|R|\geq2$, then $x_{p_k}>x_i$ for each $v_i\in L$.
\end{claim}
\begin{proof}[\bf Proof]
Suppose that $|L|\geq2$ and $x_{p_1}\leq x_j$ for some $v_j\in R$. Choose $v_s\in L\setminus\{a\}$. By Claims \ref{allnegative} and \ref{missing}, $v_sp_1$ is a positive edge and $v_s\nsim v_j$. We construct a signed graph $\Gamma^{\ast}$ from $\Gamma^{\prime}$ by deleting $v_sp_1$ and adding a positive edge $v_sv_j$ (see  Figure~\ref{fig:move}).
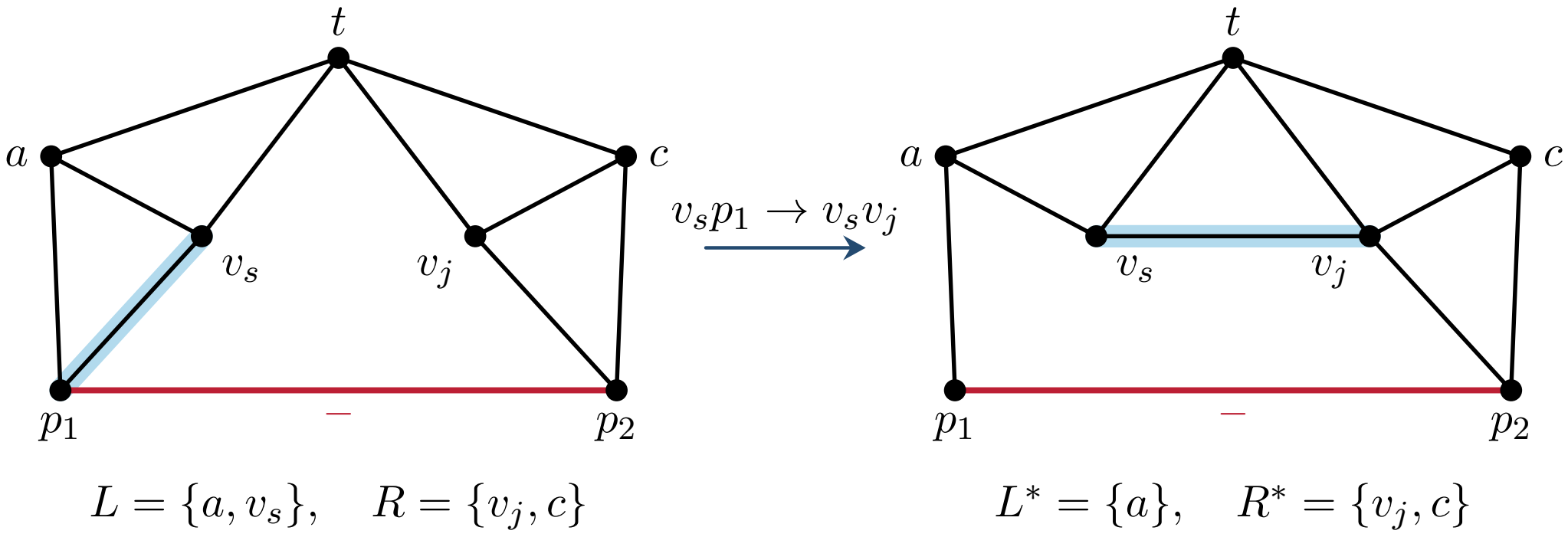
\begin{figure}[!htb]
\centering
\begin{tikzpicture}[sg]
\foreach \m/\shift in {0/0,1/7.72}{
 \begin{scope}[xshift=\shift cm]
  \coordinate (t) at (0,1.44);
  \coordinate (a) at (-2.48,.59); \coordinate (c) at (2.48,.59);
  \coordinate (s) at (-1.18,-.10); \coordinate (v) at (1.18,-.10);
  \coordinate (p) at (-2.40,-1.43); \coordinate (q) at (2.40,-1.43);
  \ifnum\m=0
   \draw[sgselected] (s)--(p); \draw[sgedge] (s)--(p);
   \node at (0,-2.43) {$L=\{a,v_s\},\quad R=\{v_j,c\}$};
  \else
   \draw[sgselected] (s)--(v); \draw[sgedge] (s)--(v);
   \node at (0,-2.43) {$L^*=\{a\},\quad R^*=\{v_j,c\}$};
  \fi
  \draw[sgedge] (t)--(a)--(s)--(t)--(v)--(c)--(t) (a)--(p) (v)--(q)--(c);
  \sgneg{p}{q}
  \foreach \z in {t,a,s,v,c,p,q}{\sgdot{\z}}
  \node[above=3.8pt] at (t) {$t$};
  \node[left=3.8pt] at (a) {$a$}; \node[right=3.8pt] at (c) {$c$};
  \node[below right=3pt] at (s) {$v_s$}; \node[below left=3pt] at (v) {$v_j$};
  \node[below=3.8pt] at (p) {$p_1$}; \node[below=3.8pt] at (q) {$p_2$};
 \end{scope}
}
\draw[change] (3.17,-0.2)--node[above=1pt] {$v_sp_1\to v_sv_j$} (4.55,-0.2);
\end{tikzpicture}
\caption{The move in Claim~\ref{move} for $g=5$. The highlighted edge moves from $v_sp_1$ to $v_sv_j$.}\label{fig:move}
\end{figure}

Since $v_s\in U$, $\mathscr{C}$ is still a negative cycle of $\Gamma^{\ast}$. Moreover, $p_1$ is the only neighbour of $v_s$ outside $D$ in $\Gamma^{\prime}$. Thus in $\Gamma^{\ast}$ the two sets $L$ and $R$ are replaced by $L^{\ast}=L\setminus\{v_s\}$ and $R^{\ast}=R$, respectively. In particular, the new edge $v_sv_j$ does not join these two sets. By the same argument as in the proof of Claim \ref{missing}, each negative cycle of $\Gamma^{\ast}$ has length at least $g$. Hence $g^-(\Gamma^{\ast})=g$.

By the Rayleigh principle, we have
$$\begin{aligned}
\lambda_1(\Gamma^{\ast})-\lambda_1(\Gamma^{\prime})
&\geq x^{\top}A(\Gamma^{\ast})x-x^{\top}A(\Gamma^{\prime})x\\
&=2x_sx_j-2x_sx_{p_1}\\
&=2x_s(x_j-x_{p_1})\geq0.
\end{aligned}$$
If $\lambda_1(\Gamma^{\ast})=\lambda_1(\Gamma^{\prime})$, then $x$ is also an eigenvector of $A(\Gamma^{\ast})$ corresponding to $\lambda_1(\Gamma^{\ast})$. By the following equations,
$$\begin{aligned}
\lambda_1(\Gamma^{\prime})x_j
&=\sum_{v_i\in N_{\Gamma^{\prime}}(v_j)}\sigma^{\prime}(v_iv_j)x_i,\\
\lambda_1(\Gamma^{\ast})x_j
&=\sum_{v_i\in N_{\Gamma^{\prime}}(v_j)}\sigma^{\prime}(v_iv_j)x_i+x_s,
\end{aligned}$$
we obtain that $x_s=0$, which contradicts Claim \ref{degree} since $v_s\sim t$. Hence $\lambda_1(\Gamma^{\ast})>\lambda_1(\Gamma^{\prime})$, a contradiction. Similarly, if $|R|\geq2$, by moving $v_sp_k$ to $v_sv_i$ for $v_s\in R\setminus\{c\}$ and $v_i\in L$, we obtain that $x_{p_k}>x_i$. Thus Claim \ref{move} holds.
\end{proof}
\begin{claim}\label{one}
$\min\{|L|,|R|\}=1$.
\end{claim}
\begin{proof}[\bf Proof]
Otherwise, assume that $|L|\geq2$ and $|R|\geq2$. Then $k\geq2$. Let
$$X=\max\{x_i:v_i\in L\cup R\},\qquad Y=\max\{x_{p_i}:1\leq i\leq k\}.$$
If $X=x_i$ for some $v_i\in L$, then $x_{p_k}>X$ by Claim \ref{move}. Similarly, if $X=x_j$ for some $v_j\in R$, then $x_{p_1}>X$. Thus $Y>X>0$.

If $Y=x_{p_i}$ for some $2\leq i\leq k-1$, then $d_{\Gamma^{\prime}}(p_i)=2$ and
$$\lambda Y\leq x_{p_{i-1}}+x_{p_{i+1}}\leq2Y,$$
contradicting $\lambda>r+1\geq2$. Without loss of generality, assume that $Y=x_{p_1}$. Since $t\in B$ and $|R|\geq2$, we have
$$|L|=|D|-|B|-|R|\leq(r+3)-1-2=r.$$
Note that $N_{\Gamma^{\prime}}(p_1)=L\cup\{p_2\}$. By the eigenvalue equation at $p_1$, we obtain
$$\lambda Y\leq\sum_{v_i\in L}x_i+x_{p_2}\leq |L|X+Y\leq rX+Y<(r+1)Y,$$
a contradiction. Hence Claim \ref{one} holds.
\end{proof}
\begin{claim}\label{both}
$L=\{a\}$ and $R=\{c\}$.
\end{claim}
\begin{proof}[\bf Proof]
By Claim \ref{one}, without loss of generality, assume that $R=\{c\}$. Suppose that $|L|\geq2$ and choose $v_s\in L\setminus\{a\}$. By Claim \ref{move}, $x_{p_1}>x_c$. On the other hand, by Claim \ref{missing}, we have
$$N_{\Gamma^{\prime}}(t)=D\setminus\{t\},\qquad
N_{\Gamma^{\prime}}(v_s)=(D\setminus\{v_s,c\})\cup\{p_1\}.$$
Since all edges incident with $t$ or $v_s$ are positive, we have
$$\begin{aligned}
\lambda x_t&=\sum_{v_i\in D}x_i-x_t,\\
\lambda x_s&=\sum_{v_i\in D}x_i-x_s-x_c+x_{p_1}.
\end{aligned}$$
Subtracting the above two equations, we obtain
$$0\leq(\lambda+1)(x_t-x_s)=x_c-x_{p_1}<0,$$
a contradiction. Thus Claim \ref{both} holds.
\end{proof}
By Claims \ref{missing} and \ref{both}, $B=U\cup\{t\}$ induces an all-positive $K_{n-g+1}$ and each vertex of $B$ is adjacent to both $a$ and $c$ by positive edges. Moreover, $ap_1\cdots p_kc$ is a negative path of length $g-2$ and all its internal vertices have degree two. It follows that $\Gamma^{\prime}$ and $H_{n,g}$ have the same underlying graph after relabelling the vertices. In both signed graphs, a cycle is negative if and only if it contains this path. By Lemma \ref{remaincycle}, $\Gamma^{\prime}$ is switching equivalent to $H_{n,g}$. Therefore, $\Gamma$ is switching isomorphic to $H_{n,g}$. This completes the proof.
\end{proof}

\end{document}